\documentclass[11pt,a4paper]{amsart}
\usepackage[T1]{fontenc}
\usepackage[utf8]{inputenc}
\usepackage{lmodern}
\usepackage{amsmath,amssymb,amsthm}
\usepackage{microtype}
\usepackage[a4paper,textwidth=145mm,textheight=228mm,centering]{geometry}
\usepackage[hidelinks]{hyperref}
\usepackage{color}
\newtheorem{theorem}{Theorem}[section]
\newtheorem{proposition}[theorem]{Proposition}
\newtheorem{lemma}[theorem]{Lemma}
\newtheorem{corollary}[theorem]{Corollary}

\newcommand{\K}{\mathbb K}
\newcommand{\R}{\mathbb R}
\newcommand{\C}{\mathbb C}
\newcommand{\Sp}[1]{\mathbb S_{#1}^n(\K)}
\newcommand{\SE}{\mathbb S_E^n(\K)}
\newcommand{\SEdual}{\mathbb S_{E'}^n(\K)}
\newcommand{\Gn}{G_n(\K)}
\newcommand{\Prob}{\mathcal P}

\DeclareMathOperator{\tr}{tr}
\DeclareMathOperator{\id}{id}

\newcommand{\dd}{\,d}

\title{Absolutely summing norms and projection \\constants
of invariant matrix spaces}

\author{Andreas Defant}
\address{Institut f\"ur Mathematik, Carl von Ossietzky Universit\"at,
26111 Oldenburg, Germany}
\email{andreas.defant@uni-oldenburg.de}

\author{Mieczys{\l}aw Masty{\l}o}
\address{Faculty of Mathematics and Computer Science,
Adam Mickiewicz University in Pozna{\'n}, 61-614 Pozna{\'n}, Poland}
\email{mieczyslaw.mastylo@amu.edu.pl}
\date{}


\begin{document}

\begin{abstract}
An exact formula for the absolutely summing norm of finite-dimensional trace class over both scalar fields 
is derived by combining Pietsch domination with Haar averaging. An asymptotically sharp Euclidean comparison 
gives the Hilbert–Schmidt leading terms for summing norms and projection constants of invariant matrix spaces, 
with uniform convergence over all Schatten classes from trace class through Hilbert–Schmidt class. A dual 
delocalization criterion extends these limits to a Lorentz endpoint and to normalized symmetric sequence lattices 
whose Euclidean embedding norms tend to infinity. Two-sided Haar averaging gives a universal asymptotic upper bound 
for projection constants, and a dimension-ratio estimate gives lower bounds for subspaces. Throughout the indicated 
Schatten range, the least dimension of a supremum-norm space admitting an embedding with distortion bounded by a~fixed 
constant greater than one grows exponentially in the square of the matrix size. A~Schur-polynomial argument gives explicit 
bounds for complex Haar trace moments and an independent proof of uniform first-moment convergence.
\end{abstract}

\maketitle
\pagestyle{plain}
\thispagestyle{plain}

\tableofcontents

\section{Introduction}

A natural problem in the local theory of Banach spaces is to determine
the projection constants of finite-dimensional spaces and understand
how they grow with the dimension. For Schatten classes and other
invariant matrix spaces, the norm is determined by singular values,
and orthogonal or unitary invariance brings Haar averaging into the
problem. Pietsch domination connects the resulting averages to
absolutely summing norms. For spaces with enough symmetries, these
norms in turn determine the projection constants.

A classical starting point is the tensor-product theorem of Gordon and
Lewis \cite[Theorem~5.6(a)]{GL}. For $H_n=\ell_2^n(\K)$,
$\K\in\{\R,\C\}$, it gives
\[
\pi_1(\mathcal L(H_n))=\pi_1(H_n)^2,
\]
where $\mathcal L(H_n)$ carries the operator norm and
$\pi_1(X)=\pi_1(\id_X)$. The identity follows by identifying
$\mathcal L(H_n)$ with $H_n^*\otimes_\varepsilon H_n$.
This identity provides a classical reference point for the trace class
and the intermediate Schatten classes. General background on summing
operators is available in \cite{DJT}.

The projection constant of the complex trace class was computed in
\cite[Theorem~2.1]{DGMMM}:
\[
\lambda(\mathbb S_1^n(\C))
=n\int_{U(n)}|\tr U|\dd m(U),
\quad
\lim_{n\to\infty}\frac{\lambda(\mathbb S_1^n(\C))}{n}
=\frac{\sqrt\pi}{2}.
\]
Here $U(n)$ is the group of complex unitary $n\times n$ matrices and
$m$ is Haar probability measure. That proof uses invariant projections
and harmonic analysis on the unitary group. Note also that
this formula is the degree-one case of the projection formula for
homogeneous polynomial spaces on complex matrix spaces in
\cite[Section~2.3.2 and Theorem~2.23]{DGMMMZ}.

The present paper applies Pietsch domination directly to the summing
norms of matrix spaces. Put
\[
G_n(\R)=O(n),\quad G_n(\C)=U(n),
\]
where $O(n)$ is the full real orthogonal group. In each case, $m$
denotes Haar probability measure. Define
\[
F_n(A)=\int_{\Gn}|\tr(AU)|\dd m(U),
\quad a_n(\K)=F_n(I_n).
\]
The trace is unnormalized. All spaces, isometries and projection constants
are understood over the indicated scalar field. The exact trace-class
formulas are
\[
\pi_1(\Sp{1})=\frac{n}{a_n(\K)},
\quad
\lambda(\Sp{1})=n a_n(\K).
\]
Over $\C$, the summing-norm identity also follows from the projection
formula in \cite{DGMMM} and the symmetry identity recalled in
Section~\ref{sec:symmetries}. The argument here obtains the summing norm
directly from Pietsch domination and treats both scalar fields uniformly.
Haar measure is an optimal Pietsch measure for the trace-function
realization of the trace class, and convexity reduces the minimization
to a scalar matrix.

More generally, let $(E^n)$ be a sequence of symmetric Banach sequence
lattices on $\K^n$, with normalized coordinate vectors. The norms may
be chosen independently in different dimensions. Write
\[
\|A\|_{\SE}=\|s(A)\|_{E^n},\quad
\varphi_E(n)=\|(1,\ldots,1)\|_{E^n},
\]
and introduce the Euclidean embedding norm and the scale-invariant
comparison parameter
\[
a_{E^n}=\|\id\colon\ell_2^n(\K)\to E^n\|,\quad
r_{E^n}=\frac{\sqrt n\,a_{E^n}}{\varphi_E(n)}\geq1.
\]
The condition $r_{E^n}\to1$ means that the normalized constant vector
$\mathbf1/\sqrt n$ asymptotically attains the norm of the embedding
$\ell_2^n(\K)\to E^n$.
The first asymptotic theorem gives two-sided estimates in terms of $r_{E^n}$.
In particular, the asymptotic condition $r_{E^n}\to1$ implies
\[
\frac{\pi_1(\SE)}n\longrightarrow c_{\K}^{-1},\quad
\frac{\lambda(\SE)}n\longrightarrow c_{\K},
\quad
c_{\R}=\sqrt{\frac2\pi},\quad c_{\C}=\frac{\sqrt\pi}{2}.
\]
The condition allows families whose Banach--Mazur distance from
Hilbert space stays bounded away from one. The equivalent formulation for
arbitrary orthogonally or unitarily invariant matrix norms is given in
Corollary~\ref{cor:invariant}.

The exact comparison $r_{E^n}=1$ holds for symmetric lattices that
are $2$-concave with constant one. The convergence is uniform over all
such exact comparisons and, more generally, over families for which
$r_{E^n}\to1$ uniformly. In particular, both limits hold uniformly for
the Schatten classes $\Sp{p}$ with $1\leq p\leq2$, including choices
of the exponent that vary with $n$. The proof uses Meckes's uniform
normal approximation for linear Haar traces \cite{Meckes} and gives
an error of order $n^{-1/2}$ when $r_{E^n}=1$. In the complex case,
a Schur--Weyl argument gives uniform bounds for even Haar trace moments
and an independent proof of the uniform first-moment limit.

The Euclidean comparison condition raises a natural question: how far do
the resulting asymptotic formulas persist beyond its scope? The
operator-norm endpoint has different limiting constants, so some
additional structure is needed. A dual delocalization criterion,
obtained by two-sided Haar averaging, identifies a broader class for
which the Hilbert--Schmidt limits remain valid. It includes the
comparison hypothesis and applies to a Lorentz endpoint whose
comparison parameter diverges.

More precisely, suppose there are nonzero
$y^{(n)}\in B_{(E^n)'}$ such that
\[
\frac{\|y^{(n)}\|_2}{a_{E^n}}\longrightarrow1,\quad
\frac{\|y^{(n)}\|_\infty}{\|y^{(n)}\|_2}\longrightarrow0.
\]
The same field-dependent limits then follow. For normalized coordinate vectors,
this hypothesis is automatic when $a_{E^n}\to\infty$. It includes the
Lorentz norm
\[
\|x\|_{E^n}=\sum_{j=1}^n(\sqrt j-\sqrt{j-1})x_j^*,
\]
whose fundamental function is $\sqrt n$, while
$r_{E^n}\sim\frac12\sqrt{\log n}$. The argument also proves, for every
sequence of orthogonally or unitarily invariant matrix norms,
\[
\limsup_{n\to\infty}\frac{\lambda(X_n)}n\leq c_{\K}.
\]
The delocalization criterion supplies a matching lower bound for the
families just described.

These constants also occur in the theorem of K\"onig, Sch\"utt and
Tomczak-Jaegermann \cite[Theorem~1]{KST}: for each fixed $1\leq p\leq2$,
\[
\lim_{N\to\infty}\frac{\lambda(\ell_p^N(\K))}{\sqrt N}=c_{\K}.
\]
Taking $N=n^2$ shows that, for each fixed $1\leq p\leq2$, the
projection constants of $\Sp{p}$ and $\ell_p^{n^2}(\K)$ have the same
leading term.
The same sequence-space asymptotic was established in
\cite[Theorem~4.9]{LM} under a local agreement condition with
$\ell_p^n$, $1<p<2$, together with a quantitative restriction on the
size of the agreement region. Corollary~4.6 and Theorem~4.7 of
\cite{LM} use a sharp Euclidean comparison that, for symmetric lattices, is equivalent
to $r_{E^n}=1$. The former gives an upper bound over both fields under
an additional vanishing condition, while the latter gives the complex
lower bound under the comparison alone. The present matrix-space
results provide a noncommutative counterpart, with uniform convergence
under $r_{E^n}\to1$ and a further extension through dual delocalization.

Section~\ref{sec:pietsch} records Pietsch domination and group averaging.
Section~\ref{sec:summing} establishes the general summing-norm bounds
and the exact trace-class formula. Symmetries and projection constants
are treated in Section~\ref{sec:symmetries}. Section~\ref{sec:asymptotics}
contains the uniform Haar estimates and the comparison-based asymptotic
conclusions. Section~\ref{sec:delocalization} proves the universal bound
and the dual delocalization criterion over both fields, and applies the
latter to the Lorentz endpoint. It also gives lower bounds for subspace
projection constants and estimates the dimension needed for embeddings
into $\ell_\infty^N$. Section~\ref{sec:schur} develops the
Schur-polynomial moment bounds and the independent complex proof of
uniform first-moment convergence.

\section{Pietsch domination and invariant measures}\label{sec:pietsch}

Throughout, $\K\in\{\R,\C\}$ and $n$ is a positive integer.
For a compact Hausdorff space $K$,
$C(K;\K)$ denotes the Banach space of continuous $\K$-valued functions
with the supremum norm; the notation $C(K)$ is used when the field is
understood. Let $\Prob(K)$ denote the regular Borel probability measures
on $K$. For a bounded linear operator $T\colon X\to Y$, the absolutely
$1$-summing norm is the least constant $C$ such that
\[
\sum_{j=1}^N\|Tx_j\|
\leq C\sup_{x^*\in B_{X^*}}\sum_{j=1}^N|x^*(x_j)|
\]
for every finite family $x_1,\ldots,x_N\in X$.

The compact-set form of Pietsch domination states that, for a linear
isometric embedding $J\colon X\to C(K)$, the operator $T$ is absolutely
$1$-summing if and only if there are $\mu\in\Prob(K)$ and $C<\infty$
such that
\[
\|Tx\|\leq C\int_K|(Jx)(t)|\dd\mu(t),\quad x\in X.
\]
Every such constant satisfies $\pi_1(T)\leq C$, and the constant
$C=\pi_1(T)$ is attained by a suitable measure; see
\cite[Chapter~2]{DJT}. In particular, the canonical embedding into
$C(B_{X^*})$, with the weak-star topology on the dual ball, gives the
usual dual-ball formulation.

For a finite family $x_1,\ldots,x_N$, the isometry $J$ gives
\[
\begin{aligned}
\sup_{x^*\in B_{X^*}}\sum_{j=1}^N |x^*(x_j)|
&=\sup_{|\theta_j|=1}\|\sum_{j=1}^N\theta_jx_j\|
=\sup_{t\in K}\sum_{j=1}^N |(Jx_j)(t)|.
\end{aligned}
\]
The first equality uses signs over $\R$ and phases over $\C$.
For the second, take the supremum norm of $\sum_j\theta_j Jx_j$
and interchange the two suprema. Thus the usual Pietsch domination
argument applies with the evaluations on $K$.

For a nonzero finite-dimensional subspace $E\subset C(K)$, put
\[
m(E,\mu)=\inf_{\substack{f\in E\\\|f\|_\infty=1}}
\int_K|f|\dd\mu.
\]
The following reformulation isolates the quantity needed for averaging.

\begin{proposition}\label{prop:compact}
For every nonzero finite-dimensional $E\subset C(K)$,
\[
\pi_1(E)=\min_{\mu\in\Prob(K)}m(E,\mu)^{-1}
=\Big(\max_{\mu\in\Prob(K)}m(E,\mu)\Big)^{-1},
\]
with $1/0=\infty$. In particular, an optimal measure exists.
\end{proposition}
\begin{proof}
For a fixed $\mu$, the least domination constant for $\id_E$ is
$m(E,\mu)^{-1}$. The assertion follows from Pietsch domination, including
attainment with constant $\pi_1(E)$.
\end{proof}

Let a compact group $G$ act continuously on $K$. The action is transitive
if, for any $s,t\in K$, there exists $g\in G$ such that $gs=t$.
Suppose that $f\circ g\in E$ for every $f\in E$ and $g\in G$, where
$(f\circ g)(t)=f(gt)$. Each such map preserves the supremum norm.

\begin{proposition}\label{prop:average}
For $\mu\in\Prob(K)$, its group average $\overline\mu$ is invariant and
satisfies $m(E,\overline\mu)\geq m(E,\mu)$. Consequently, an optimal
Pietsch measure can be chosen invariant. If the action is transitive,
the unique invariant probability measure $\nu$ satisfies
\[
\pi_1(E)=m(E,\nu)^{-1}.
\]
\end{proposition}
\begin{proof}
Define the average by
\[
\int_K h\dd\overline\mu
=\int_G\int_K h(gt)\dd\mu(t)\dd m_G(g),\quad h\in C(K).
\]
Haar invariance gives invariance of $\overline\mu$. For $f\in E$ of
supremum norm one, every $f\circ g$ also has norm one, so
\[
\int_K|f|\dd\overline\mu
=\int_G\int_K|f(gt)|\dd\mu(t)\dd m_G(g)
\geq m(E,\mu).
\]
Taking the infimum gives the inequality.
For a transitive action, the image of Haar measure under
$g\mapsto gt_0$ is invariant. Moreover,
$\int_G h(gt)\dd m_G(g)$ is independent of $t$ by transitivity and
right invariance. Integration against any invariant probability measure
proves uniqueness. Averaging an optimal measure completes the proof.
\end{proof}

\section{Summing norms of invariant matrix spaces}\label{sec:summing}

Let $E^n=(\K^n,\|\cdot\|_{E^n})$ be a symmetric Banach sequence
lattice: its norm depends only on the coordinate moduli and is invariant
under permutations. The coordinate vectors are normalized by
$\|e_j\|_{E^n}=1$. The Köthe dual $(E^n)'$ has norm
\[
\|y\|_{(E^n)'}
=\sup_{\|x\|_{E^n}\leq1}\sum_{j=1}^n|x_jy_j|.
\]
For $1\leq k\leq n$, set
\[
\varphi_n(k)=\|\sum_{j=1}^k e_j\|_{E^n},\quad
\varphi_E(n)=\varphi_n(n).
\]
The first notation records the possible dependence on both $n$ and $k$;
the diagonal value $\varphi_n(n)$ is used in the comparison estimates.
No consistency between the norms in different dimensions is assumed.
If the spaces are sections of a fixed symmetric sequence space $E$,
then $\varphi_n(k)=\varphi_E(k)$ for $k\leq n$.

Symmetry gives the exact dual relation
\[
\varphi_E(n)\varphi_{E'}(n)=n.
\]
Indeed, averaging all permutations of $|x|$ gives the constant vector
$n^{-1}(\sum_j|x_j|)\mathbf1$. Convexity implies
\[
\frac{\varphi_E(n)}n\sum_j|x_j|\leq\|x\|_{E^n}.
\]
Taking the supremum over the unit ball proves
$\|\mathbf1\|_{(E^n)'}\leq n/\varphi_E(n)$, and equality follows
by testing at $x=\mathbf1/\varphi_E(n)$.

For $A\in M_n(\K)$, let $s(A)=(s_1(A),\ldots,s_n(A))$ be its singular
values in decreasing order. The associated Schatten class is
\[
\SE=(M_n(\K),\|\cdot\|_{\SE}),\quad
\|A\|_{\SE}=\|s(A)\|_{E^n}.
\]
The notation $\mathbb S_E^n$ suppresses the redundant superscript on the
sequence-space index. The standard symmetric-gauge construction gives
a Banach norm invariant under left and right multiplication by $\Gn$.
Under the bilinear trace pairing, the dual of $\SE$ is $\SEdual$,
the matrix space associated with $(E^n)'$. The singular-value
trace inequality gives
\[
|\tr(AB)|\leq\sum_j s_j(A)s_j(B)
\leq\|A\|_{\SE}\|B\|_{\SEdual}.
\]

Conversely, write $B=VDW^*$, where
$D=\operatorname{diag}(s(B))$. Choose a nonnegative $x$ in the unit
ball of $E^n$ that attains the dual norm of $s(B)$, and set
$A=W\operatorname{diag}(x)V^*$. Then $\|A\|_{\SE}=\|x\|_{E^n}\leq1$
and $\tr(AB)=\sum_j x_js_j(B)=\|B\|_{\SEdual}$. In the complex case the bilinear
pairing makes the associated functionals complex-linear.

For $E^n=\ell_p^n(\K)$, this construction gives the usual Schatten class
$\Sp{p}$; its norm is $(\sum_j s_j(A)^p)^{1/p}$ for $p<\infty$ and the
operator norm for $p=\infty$. Conjugate exponents correspond to dual
sequence norms. In particular, $\|A\|_2=(\tr(AA^*))^{1/2}$ denotes
the Hilbert--Schmidt norm, where $A^*$ is the transpose in the real case
and the conjugate transpose in the complex case.
The function $F_n$ is convex, absolutely homogeneous and
invariant under left and right multiplication by members of $\Gn$.

Define the two extremal averages
\[
\alpha_E=\inf_{\|A\|_{\SE}=1}F_n(A),\quad
\beta_{E'}=\sup_{\|B\|_{\SEdual}\leq1}F_n(B).
\]
Their dependence on $n$ and $\K$ is suppressed. For $E^n=\ell_p^n$ and
conjugate exponent $q$, they will also be denoted by $\alpha_{p,n}$ and
$\beta_{q,n}$. The first quantity is positive: for $A\ne0$, a
singular-value decomposition supplies $U\in\Gn$ with
$\tr(AU)=\|A\|_1>0$. Continuity and positivity of Haar measure on
nonempty open sets imply $F_n(A)>0$, and compactness of the unit sphere
gives $\alpha_E>0$.

The following bounds hold for every symmetric sequence norm.

\begin{proposition}\label{prop:bounds}
For every symmetric Banach sequence lattice $E^n$,
\[
\frac{\varphi_E(n)}{\beta_{E'}}
\leq\pi_1(\SE)
\leq\frac{\varphi_{E'}(n)}{\alpha_E}
=\frac{n}{\varphi_E(n)\alpha_E}.
\]
\end{proposition}
\begin{proof}
Put $\psi=\varphi_{E'}(n)$. By definition of $\alpha_E$,
\[
\|A\|_{\SE}\leq\frac{\psi}{\alpha_E}
\int_{\Gn}|\tr(A\psi^{-1}U)|\dd m(U).
\]
Every $\psi^{-1}U$ has dual norm one, so its Haar distribution is a
probability measure on the dual unit ball. Pietsch domination gives
the upper bound.

Conversely, let $\mu$ be an optimal Pietsch measure on $B_{\SEdual}$.
Substitute $A=U\in\Gn$ in the domination inequality and integrate in
$U$. Since $\|U\|_{\SE}=\varphi_E(n)$, Tonelli's theorem gives
\[
\varphi_E(n)\leq\pi_1(\SE)
\int_{B_{\SEdual}}F_n(B)\dd\mu(B)
\leq\pi_1(\SE)\beta_{E'}.
\]
\end{proof}

For $E^n=\ell_p^n$ and conjugate exponent $q$, this becomes
\[
\frac{n^{1/p}}{\beta_{q,n}}
\leq\pi_1(\Sp{p})\leq\frac{n^{1/q}}{\alpha_{p,n}}.
\]

For trace class, singular-value averaging evaluates the lower extremum
exactly, and the two bounds coincide.

\begin{theorem}\label{thm:exact}
For every $n\geq1$ and $\K\in\{\R,\C\}$,
\[
\alpha_{1,n}=\frac{a_n(\K)}n,
\quad \beta_{\infty,n}=a_n(\K),
\quad \pi_1(\Sp{1})=\frac{n}{a_n(\K)}.
\]
\end{theorem}
\begin{proof}
Let $D$ be the diagonal matrix of singular values of $A$.
Haar invariance gives $F_n(A)=F_n(D)$. For the permutation matrices
$P_\sigma$, $\sigma\in\mathfrak S_n$,
\[
\frac1{n!}\sum_{\sigma\in\mathfrak S_n}P_\sigma DP_\sigma^*
=\frac{\|A\|_1}{n}I_n.
\]
Convexity implies
\[
\frac{a_n(\K)}n\|A\|_1
=F_n\bigg(\frac{\|A\|_1}{n}I_n\bigg)
\leq\frac1{n!}\sum_\sigma F_n(P_\sigma DP_\sigma^*)=F_n(A).
\]
Equality holds at $A=I_n/n$.

Every matrix in the operator-norm unit ball is a convex combination of
members of $\Gn$. Indeed, if $B=VDW^*$ with $0\leq D\leq I_n$,
choose independent signs with $\mathbb E\varepsilon_j=D_{jj}$.
Then $B$ is the expectation of
$V\operatorname{diag}(\varepsilon_1,\ldots,\varepsilon_n)W^*$.
Convexity gives $F_n(B)\leq a_n(\K)$, with equality at $I_n$.
Proposition~\ref{prop:bounds} now gives the summing-norm formula.
\end{proof}

The invariant-measure interpretation explains why the trace-class
calculation is exact. The map
\[
J\colon \Sp{1}\longrightarrow C(\Gn;\K),\quad (JA)(U)=\tr(AU),
\]
is an isometry: trace duality gives one inequality, while a decomposition
$A=VDW^*$ and the choice $U=WV^*$ give equality.
The product group $\Gn\times\Gn$ acts transitively by
$(V,W)\cdot U=VUW^*$ and preserves $J(\Sp{1})$, since
\[
(JA)(VUW^*)=\tr(W^*AVU).
\]
Proposition~\ref{prop:average} therefore gives
\[
\pi_1(\Sp{1})
=(\inf_{\|A\|_1=1}F_n(A))^{-1}.
\]
For $p>1$, the trace-function map satisfies $\|JA\|_\infty=\|A\|_1$
and is therefore not an isometric realization of $\Sp{p}$ when $n>1$.
Proposition~\ref{prop:average} consequently does not give an exact
summing-norm formula for this realization.

The full orthogonal group is essential for this realization. For
$A=\operatorname{diag}(1,-1)$, one has $\tr(AQ)=0$ for all $Q\in SO(2)$,
although $\|A\|_1=2$.

\section{Symmetries and projection constants}\label{sec:symmetries}

For a finite-dimensional Banach space $X$, its absolute projection
constant is
\[
\lambda(X)=\sup_{J\colon X\hookrightarrow Y}
\inf\{\|P\|:P\colon Y\to JX,\ P|_{JX}=\id_{JX}\},
\]
where $J$ ranges over linear isometric embeddings into Banach spaces over
the same field, and the projections are bounded and linear.
The space $X$ has enough symmetries if the linear operators commuting
with all its surjective linear isometries are exactly the scalar
multiples of the identity. In that case,
\[
\pi_1(X)\lambda(X)=\dim_{\K}X;
\]
see \cite{GG} and \cite[Lemmas~2.1 and~2.4]{GL}. The trace-duality
formula for the projection constant is
\[
\lambda(X)=\sup\{|\tr T|:T\colon X\to X,\ \pi_1(T)\leq1\}.
\]
Averaging $T$ under conjugation by the compact group of surjective linear
isometries preserves its trace and does not increase $\pi_1(T)$. The
average is a scalar multiple $t\id_X$, so its trace has modulus at most
$\dim_{\K}X/\pi_1(X)$. Equality follows by taking
$T=\id_X/\pi_1(X)$. The argument applies over both scalar fields.

The next lemma verifies this symmetry property for every symmetric
sequence norm.

\begin{lemma}\label{lem:symmetries}
For every symmetric Banach sequence lattice $E^n$, the space $\SE$
has enough symmetries. In particular, this holds for $\Sp{p}$,
$1\leq p\leq\infty$.
\end{lemma}
\begin{proof}
Left and right multiplication by matrices in $\Gn$ are surjective
isometries. Let $T\colon M_n(\K)\to M_n(\K)$ commute with all these maps.
The linear span of $\Gn$ is $M_n(\K)$: if $D_i$ is diagonal with entry
$-1$ in position $i$ and $1$ elsewhere, then
\[
E_{ii}=\frac{I_n-D_i}{2},\quad
E_{ji}=\frac{P-PD_i}{2}
\]
for any permutation matrix $P$ with $Pe_i=e_j$.
Thus $T$ commutes with left and right multiplication by every matrix.
Putting $B=T(I_n)$ gives
\[
T(A)=AB=BA,\quad A\in M_n(\K).
\]
The center of $M_n(\K)$ consists of scalar matrices, so $T$ is scalar.

Every operator commuting with all surjective linear isometries is therefore scalar, since it commutes in particular with the left and right multiplications.
\end{proof}

Combining the symmetry identity with the exact summing norm gives the
projection formulas over both fields.

\begin{theorem}\label{thm:projection}
For every $n\geq1$,
\[
\lambda(\mathbb S_1^n(\R))
=n\int_{O(n)}|\tr Q|\dd m(Q),
\quad
\lambda(\mathbb S_1^n(\C))
=n\int_{U(n)}|\tr U|\dd m(U).
\]
\end{theorem}
\begin{proof}
Since $\dim_{\K}\Sp{1}=n^2$, Theorem~\ref{thm:exact} gives
$\lambda(\Sp{1})=n^2/\pi_1(\Sp{1})=n a_n(\K)$.
\end{proof}
The complex formula recovers \cite{DGMMM}. The real formula follows from
the same domination and convexity argument on $O(n)$.

The Banach--Mazur distance from the commutative trace class has order $n$:
\[
\lambda(\mathcal L(\ell_2^n(\K)))
\leq d(\Sp{1},\ell_1^{n^2}(\K))\leq n.
\]
For the upper bound, entrywise identification gives
\[
\|A\|_1\leq\sum_{i,j}|a_{ij}|\leq n\|A\|_2\leq n\|A\|_1.
\]
For the lower bound, use duality of Banach--Mazur distance,
$\lambda(X)\leq d(X,Y)\lambda(Y)$, and
$\lambda(\ell_\infty^{n^2}(\K))=1$.
Gordon--Lewis \cite[Theorem~5.6]{GL} gives
$\lambda(\mathcal L(\ell_2^n(\K)))=\lambda(\ell_2^n(\K))^2\asymp n$.

\section{Uniform Haar estimates and matrix-space asymptotics}\label{sec:asymptotics}

The bounds in Proposition~\ref{prop:bounds} reduce the asymptotic
problem to the two extrema of $F_n$. A uniform estimate under
Hilbert--Schmidt normalization controls both. Convergence in distribution
of $\tr U$ alone is insufficient for this purpose. An independent
moment proof of the complex convergence appears in Section~\ref{sec:schur}.

\subsection{A uniform first-moment estimate}

For Borel probability measures $\mu$ and $\nu$ on $\R$, their total
variation distance is
\[
d_{\mathrm{TV}}(\mu,\nu)
:=\sup_{B\in\mathcal B(\R)}|\mu(B)-\nu(B)|,
\]
where $\mathcal B(\R)$ is the Borel sigma-algebra. With this convention,
\[
\bigg|\int h\dd\mu-\int h\dd\nu\bigg|
\leq2\|h\|_\infty d_{\mathrm{TV}}(\mu,\nu)
\]
for every bounded Borel measurable real-valued function $h$.
The notation $\mathcal L(X)$ denotes the law of a real-valued random
variable $X$, and $N(0,v)$ denotes the centered normal law with variance
$v>0$. Uniform normal approximation gives the following estimate.

\begin{lemma}\label{lem:uniform}
For each $\K\in\{\R,\C\}$, there is a nonnegative sequence
$\varepsilon_n=O(n^{-1/2})$ such that
\[
(c_{\K}-\varepsilon_n)\frac{\|A\|_2}{\sqrt n}
\leq F_n(A)\leq
(c_{\K}+\varepsilon_n)\frac{\|A\|_2}{\sqrt n},
\quad A\in M_n(\K).
\]
\end{lemma}
\begin{proof}
The case $A=0$ is immediate. By homogeneity, it suffices to consider
$\|A\|_2=\sqrt n$.
Let $U$ have Haar distribution and put
\[
X_A=\begin{cases}\tr(AU),&\K=\R,\\
\operatorname{Re}\tr(AU),&\K=\C.
\end{cases}
\quad
v_{\R}=1,\quad v_{\C}=\frac12.
\]
Under this normalization, Meckes \cite[Theorems~4 and~6 in the arXiv
version]{Meckes} gives, for $n\geq8$,
\[
d_{\mathrm{TV}}(\mathcal L(X_A),N(0,v_{\K}))\leq\delta_{n,\K},
\quad
\delta_{n,\R}=\frac{2\sqrt3}{n-1},\quad
\delta_{n,\C}=\frac4n.
\]
The real bound holds already for $n\geq2$. The unitary theorem is
stated for real projections of the complex trace and therefore applies
directly to $X_A$ with variance $1/2$. In particular,
$\delta_{n,\K}=O(n^{-1})$ independently of $A$.
The matrix-entry second-moment identities for Haar measure give
$\mathbb E|\tr(AU)|^2=\|A\|_2^2/n=1$.
In the complex case rotational invariance therefore gives
$\mathbb E X_A^2=1/2$; in the real case $\mathbb E X_A^2=1$.

Let $Z$ have distribution $N(0,v_{\K})$ and set
$h_R(x)=\min\{|x|,R\}$, with $u_+=\max\{u,0\}$.
The bounded-function estimate above and
$(|x|-R)_+\leq x^2/R$ give, for every $R>0$,
\[
\begin{aligned}
\big|\mathbb E|X_A|-\mathbb E|Z|\big|
&\leq |\mathbb E h_R(X_A)-\mathbb E h_R(Z)|
 +\mathbb E(|X_A|-R)_++\mathbb E(|Z|-R)_+\\
&\leq2R\delta_{n,\K}+\frac{2v_{\K}}R.
\end{aligned}
\]
Taking $R=\sqrt n$ gives, uniformly over the normalized matrices,
\[
\big|\mathbb E|X_A|-\mathbb E|Z|\big|=O(n^{-1/2}),
\quad \mathbb E|Z|=\sqrt{2v_{\K}/\pi}.
\]
This proves the real assertion. In the complex case,
$e^{i\theta}I_n$ belongs to $U(n)$, so Haar invariance implies that
$e^{i\theta}U$ and $U$ have the same distribution for every real $\theta$.
Consequently, $e^{i\theta}\tr(AU)$ and $\tr(AU)$ also have the same
distribution. For a fixed $z=re^{i\alpha}\in\C$, periodicity gives
\[
\begin{aligned}
\frac1{2\pi}\int_0^{2\pi}|\operatorname{Re}(e^{i\theta}z)|\dd\theta
&=\frac{r}{2\pi}\int_0^{2\pi}|\cos(\theta+\alpha)|\dd\theta =\frac{2r}{\pi},
\end{aligned}
\]
since $\int_0^{2\pi}|\cos\theta|\dd\theta=4$; the identity also holds
when $z=0$. Averaging the distributional invariance in $\theta$ and
applying Tonelli's theorem therefore yields
\[
\mathbb E|\operatorname{Re}\tr(AU)|
=\frac1{2\pi}\mathbb E\int_0^{2\pi}
|\operatorname{Re}(e^{i\theta}\tr(AU))|\dd\theta
=\frac2\pi F_n(A).
\]
Thus the limiting complex absolute moment is
$(\pi/2)\sqrt{1/\pi}=\sqrt\pi/2$.
For each $n\geq1$, define $\varepsilon_n$ as the supremum of the
absolute error on $\|A\|_2=\sqrt n$. This supremum is finite by
compactness, and the preceding argument gives
$\varepsilon_n=O(n^{-1/2})$. The finitely many dimensions $n<8$ require
no normal-approximation estimate. Rescaling proves the assertion.
\end{proof}

\subsection{Uniform asymptotics}

The uniform Haar estimate gives quantitative bounds for every symmetric
sequence norm. Write $a_E=a_{E^n}$ and $r_E=r_{E^n}$ for the quantities
from the Introduction. Testing at $\mathbf1/\sqrt n$ gives $r_E\geq1$,
and $r_E=1$ is equivalent to
\[
\|x\|_{E^n}\leq\frac{\varphi_E(n)}{\sqrt n}\|x\|_2,
\quad x\in\K^n.
\]
Both $r_E$ and the conclusions below are unchanged by multiplication
of the sequence norm by a positive scalar.

\begin{samepage}
\begin{theorem}\label{thm:asymptotics}
Fix $\K\in\{\R,\C\}$. There are a nonnegative sequence
$\varepsilon_n=O(n^{-1/2})$ and an integer $n_0$, depending only on $\K$,
such that, for every $n\geq n_0$, $\varepsilon_n<c_{\K}$ and every
symmetric Banach sequence lattice $E^n$, with arbitrary coordinate
normalization, satisfies
\[
\frac{n}{c_{\K}+\varepsilon_n}
\leq\pi_1(\SE)
\leq\frac{nr_E}{c_{\K}-\varepsilon_n},
\]
\[
\frac{c_{\K}-\varepsilon_n}{r_E}
\leq\frac{\lambda(\SE)}n
\leq c_{\K}+\varepsilon_n.
\]
Consequently, if $r_{E^n}\to1$, then
\[
\frac{\pi_1(\SE)}n\longrightarrow c_{\K}^{-1},\quad
\frac{\lambda(\SE)}n\longrightarrow c_{\K}.
\]
For any nonempty family $(E_t^n)_{t\in T_n}$ satisfying
$\sup_{t\in T_n}r_{E_t^n}\to1$, both convergences are uniform in $t$.
In particular, both errors are $O(n^{-1/2})$, uniformly over all
norms satisfying $r_E=1$.
\end{theorem}
\end{samepage}
\begin{proof}
Let $\varepsilon_n$ be the sequence in Lemma~\ref{lem:uniform} and
choose $n_0$ such that $\varepsilon_n<c_{\K}$ for $n\geq n_0$.
The definition of $a_E$, applied to singular values, gives
$\|A\|_{\SE}\leq a_E\|A\|_2$. Hence Lemma~\ref{lem:uniform} implies
\[
\alpha_E\geq\frac{c_{\K}-\varepsilon_n}{\sqrt n\,a_E}
=\frac{c_{\K}-\varepsilon_n}{r_E\varphi_E(n)}.
\]
Proposition~\ref{prop:bounds} gives the upper bound for the summing
norm. The norm-independent lower bound follows from
Proposition~\ref{prop:universal-upper}, whose proof uses only
Lemma~\ref{lem:uniform} and the symmetry identity from
Section~\ref{sec:symmetries}. The identity
$\lambda(\SE)\pi_1(\SE)=n^2$ then gives both projection estimates.
Taking limits proves the remaining assertions, since the sequence
$\varepsilon_n$ and the threshold $n_0$ are independent of the norms.
For $r_E=1$, the displayed bounds give the asserted error rates, since
$c_{\K}-\varepsilon_n$ is bounded away from zero for large $n$.
\end{proof}

\subsection{Invariant matrix norms chosen independently in each dimension}

The preceding theorem has an intrinsic matrix formulation. Let $\nu_n$
be a norm on $M_n(\K)$ satisfying
\[
\nu_n(UAV)=\nu_n(A),\quad U,V\in G_n(\K),
\]
and write $X_n=(M_n(\K),\nu_n)$. Set
\[
b_n=\sup_{\|A\|_2=1}\nu_n(A),\quad
\rho_n=\frac{\sqrt n\,b_n}{\nu_n(I_n)}\geq1.
\]
The lower bound follows by taking $A=I_n/\sqrt n$.
The parameter $\rho_n$ is unaffected by rescaling $\nu_n$.
The symmetric-gauge correspondence is recalled, together with the
structure of isometries for invariant norms, in \cite[Sections~1--2]{CLS}.
For the projection estimates, invariance under left and right
multiplication is sufficient; the full isometry group need not be
classified.

\begin{corollary}\label{cor:invariant}
For every sequence $(\nu_n)$ of invariant norms as above, the sequence
$\varepsilon_n$ and the threshold $n_0$ in
Theorem~\ref{thm:asymptotics} satisfy
\[
\frac{n}{c_{\K}+\varepsilon_n}
\leq\pi_1(X_n)
\leq\frac{n\rho_n}{c_{\K}-\varepsilon_n},
\]
\[
\frac{c_{\K}-\varepsilon_n}{\rho_n}
\leq\frac{\lambda(X_n)}n
\leq c_{\K}+\varepsilon_n,
\quad n\geq n_0.
\]
In particular, $\rho_n\to1$ implies
\[
\frac{\pi_1(X_n)}n\longrightarrow c_{\K}^{-1},\quad
\frac{\lambda(X_n)}n\longrightarrow c_{\K}.
\]
The conclusions hold over both scalar fields, without compatibility
between the norms in different dimensions.
\end{corollary}
\begin{proof}
Define $q_n(z)=\nu_n(\operatorname{diag}z)$ on $\K^n$.
Diagonal orthogonal or unitary multipliers and permutation matrices
show that $q_n$ is a symmetric sequence norm. A singular-value
decomposition gives $\nu_n(A)=q_n(s(A))$.
Moreover,
\[
b_n=\|\id\colon\ell_2^n\to(\K^n,q_n)\|,\quad
q_n(\mathbf1)=\nu_n(I_n).
\]
The first equality follows because singular values preserve the
Hilbert--Schmidt norm and every nonnegative vector occurs as the
singular-value vector of a diagonal matrix.
After dividing $q_n$ by $q_n(e_1)>0$, its coordinate vectors are
normalized and its comparison parameter is exactly $\rho_n$.
The resulting matrix space is linearly isometric to $X_n$ by scalar
multiplication. Theorem~\ref{thm:asymptotics} therefore applies.
\end{proof}

For example, let $t_n>0$ tend to zero and put
\[
\nu_n(A)=\|A\|_2+t_n\|A\|_\infty.
\]
Here $b_n=1+t_n$, attained at a rank-one matrix of Hilbert--Schmidt
norm one, and $\nu_n(I_n)=\sqrt n+t_n$. Thus
\[
\rho_n=\frac{1+t_n}{1+t_n/\sqrt n}\longrightarrow1.
\]
For $n>1$, $\rho_n>1$, so the exact comparison is not satisfied.
Nevertheless, both limits follow from Corollary~\ref{cor:invariant}.

The condition is also stable under uniformly small multiplicative
changes of norm. More precisely, suppose $\nu_n^0$ has comparison
parameter $\rho_n^0\to1$ and
\[
u_n\nu_n^0(A)\leq\nu_n(A)\leq v_n\nu_n^0(A),\quad
0<u_n\leq v_n,\quad v_n/u_n\to1.
\]
Then $1\leq\rho_n\leq(v_n/u_n)\rho_n^0\to1$, and the same conclusions
hold whenever $\nu_n$ is invariant. In particular, this applies to
such perturbations of $\|\cdot\|_{p_n}$ for arbitrary
$p_n\in[1,2]$.

\subsection{Examples and relation to sequence-space results}

The $2$-concavity constant gives an upper bound for the comparison
parameter $r_{E^n}$. A Banach sequence lattice $E^n$ is $2$-concave
if there is a constant $M$ such that, for every finite family
$x^{(1)},\ldots,x^{(N)}$ in $E^n$,
\[
\Big(\sum_{j=1}^N\|x^{(j)}\|_{E^n}^2\Big)^{1/2}
\leq M\Big\|\Big(\sum_{j=1}^N|x^{(j)}|^2\Big)^{1/2}\Big\|_{E^n},
\]
where the modulus, sum and square root inside the norm are coordinatewise.
The least such $M$, denoted by $M_{(2)}(E^n)$, is the $2$-concavity
constant of $E^n$; see \cite[Section~1.d]{LT}.

\begin{corollary}\label{cor:concavity}

If each $E^n$ is symmetric and $M_{(2)}(E^n)\to1$, then
\[
\frac{\pi_1(\SE)}n\longrightarrow c_{\K}^{-1},\quad
\frac{\lambda(\SE)}n\longrightarrow c_{\K}.
\]
For a family $(E_t^n)_{t\in T_n}$ with $T_n$ nonempty, both limits are
uniform in $t$ whenever $\sup_{t\in T_n} M_{(2)}(E_t^n)\to1$.
In particular, convergence is uniform over all symmetric sequence
norms with $2$-concavity constant one.
\end{corollary}
\begin{proof}

Apply $2$-concavity to the vectors $(n!)^{-1/2}P_\sigma x$, indexed by
$\sigma\in\mathfrak S_n$. Their squared $E^n$-norms sum to $\|x\|_{E^n}^2$.
In each coordinate the average of $|P_\sigma x|^2$ equals
$\|x\|_2^2/n$, since each $|x_j|^2$ occurs $(n-1)!$ times.
It follows that
\[
\|x\|_{E^n}
\leq M_{(2)}(E^n)\frac{\varphi_E(n)}{\sqrt n}\|x\|_2.
\]
Taking the supremum over $\|x\|_2=1$ and testing at
$x=\mathbf1/\sqrt n$ gives
\[
1\leq r_{E^n}\leq M_{(2)}(E^n).
\]
Thus $r_{E^n}\to1$, and the same comparison gives uniform convergence of
$r_{E_t^n}$ to one under the stated uniform hypothesis.
Theorem~\ref{thm:asymptotics} applies.
\end{proof}

For the Schatten classes, the convergence is uniform in $1\leq p\leq2$.

\begin{corollary}\label{cor:p}
For either scalar field,
\[
\lim_{n\to\infty}\sup_{1\leq p\leq2}
\bigg|\frac{\pi_1(\Sp{p})}{n}-c_{\K}^{-1}\bigg|=0,
\quad
\lim_{n\to\infty}\sup_{1\leq p\leq2}
\bigg|\frac{\lambda(\Sp{p})}{n}-c_{\K}\bigg|=0.
\]
Both suprema are $O(n^{-1/2})$.
\end{corollary}
\begin{proof}
For $E^n=\ell_p^n(\K)$ and $1\leq p\leq2$,
\[
\varphi_E(n)=n^{1/p},\quad
\|\id\colon \ell_2^n\to\ell_p^n\|=n^{1/p-1/2}.
\]
The uniform bounds in Theorem~\ref{thm:asymptotics} are independent of $p$.
\end{proof}

The exact Euclidean comparison is strictly weaker than $2$-concavity with
constant one.
For $n\geq3$, the symmetric normalized lattice norm
\[
\|x\|_{E^n}=\max\{\|x\|_\infty,\ n^{-1/2}\|x\|_1\}
\]
satisfies $\varphi_E(n)=\sqrt n$ and $\|x\|_{E^n}\leq\|x\|_2$,
so its Euclidean embedding norm is one. However,
\[
\|e_1+e_2\|_{E^n}=\max\{1,2/\sqrt n\}<\sqrt2
=(\|e_1\|_{E^n}^2+\|e_2\|_{E^n}^2)^{1/2},
\]
which contradicts $2$-concavity with constant one.

The exact comparison $r_E=1$ has a sequence-space antecedent in
\cite[Corollary~4.6 and Theorem~4.7]{LM}. In the present symmetric setting,
duality and $\varphi_E(n)\varphi_{E'}(n)=n$ give the equivalence
\[
\|\id\colon \ell_2^n\to E^n\|=\frac{\varphi_E(n)}{\sqrt n}
\quad\Longleftrightarrow\quad
\|\id\colon (E^n)'\to\ell_2^n\|
=\frac{\sqrt n}{\varphi_{E'}(n)}.
\]
The latter is precisely the Euclidean comparison used there.
Corollary~4.6 of \cite{LM} also assumes
\[
\|\id\colon (E^n)'\to\ell_\infty^n\|
\frac{\varphi_{E'}(n)}{\sqrt n}\longrightarrow0
\]
and concludes $\limsup\lambda(E^n)/\sqrt n\leq c_{\K}$.
In the complex case, Theorem~4.7 supplies the matching lower bound
under the Euclidean comparison alone. Theorem~4.9 proves the full limit
over both fields when, for some fixed $1<p<2$ and numbers
$t_n\in(0,1]$, the unit spheres satisfy, for all sufficiently large $n$,
\[
S_{\ell_p^n}\cap t_nB_{\ell_\infty^n}
=S_{E^n}\cap t_nB_{\ell_\infty^n},\quad
\frac{n^{1/2-1/p}}{t_n}\longrightarrow0.
\]
This local agreement implies the exact Euclidean comparison by
\cite[Lemma~4.8]{LM}. These results concern the $n$-dimensional sequence
spaces $E^n$. Theorem~\ref{thm:asymptotics} concerns the
$n^2$-dimensional matrix spaces $\SE$ and requires no additional
vanishing condition involving the fundamental function.

At $p=1$, Corollary~\ref{cor:p} gives
\[
\lim_{n\to\infty}\frac{\lambda(\mathbb S_1^n(\R))}{n}
=\sqrt{\frac2\pi},
\quad
\lim_{n\to\infty}\frac{\lambda(\mathbb S_1^n(\C))}{n}
=\frac{\sqrt\pi}{2}.
\]
The complex limit recovers \cite{DGMMM}. For $p=2$, the space is
Hilbertian of dimension $n^2$, consistent with the classical Hilbert-space
projection constants.

Combining Corollary~\ref{cor:p} with the theorem of K\"onig, Sch\"utt
and Tomczak-Jaegermann \cite[Theorem~1]{KST}, applied with $N=n^2$, gives, for
each fixed $1\leq p\leq2$,
\[
\lim_{n\to\infty}
\frac{\lambda(\Sp{p})}{\lambda(\ell_p^{n^2}(\K))}=1.
\]
In particular, $\Sp{1}$ and $\ell_1^{n^2}(\K)$ have asymptotically equal
projection constants, although their Banach--Mazur distance has order
$n$ by the comparison in Section~\ref{sec:symmetries}.

\section{A dual delocalization criterion}\label{sec:delocalization}

Fix the scalar field and write
\[
X_n:=\mathbb S_E^n(\K),\quad
X_n^*=\mathbb S_{E'}^n(\K).
\]
The duality is the bilinear trace pairing from
Section~\ref{sec:summing}. Coordinate normalization is required only
where explicitly stated. The notation used in the estimates is
\[
c:=c_{\K},\quad \kappa_{\R}=2,\quad \kappa_{\C}=1.
\]

The nonnegative error sequence $\varepsilon_n=O(n^{-1/2})$ is the
sequence from Lemma~\ref{lem:uniform} for the fixed field. Fix $n_0\geq2$,
depending only on $\K$, such that $\varepsilon_n<c$ for every $n\geq n_0$.
The lower bounds for $H_n$ and the estimates derived from them are stated
for $n\geq n_0$.

The comparison parameter from Section~\ref{sec:asymptotics} need not tend
to one for the Hilbert--Schmidt asymptotic to persist. A different
sufficient condition is supplied by vectors in the dual unit ball whose
Euclidean norms are nearly maximal and whose coordinates are small
relative to those norms. The proof uses two independent Haar
averages on $\Gn$. The details of the required moment calculation and domination
argument are included below.

Recall $a_E=a_{E^n}$. Finite-dimensional norm duality gives
\[
a_E=\|\id\colon(E^n)'\to\ell_2^n\|.
\]
Equivalently,
\[
a_E
=\sup_{A\ne0}\frac{\|A\|_{X_n}}{\|A\|_2}
=\sup_{B\in B_{X_n^*}}\|B\|_2.
\]
These identities follow by applying the corresponding sequence-space
identities to singular values. In particular, both extrema are attained.
The notation $a_{E^n}$ records dimension dependence and is distinct from
the Haar trace average $a_n(\K)$ used earlier.

For $A,B\in M_n(\K)$, define
\[
H_n(A,B):=\int_{\Gn}\int_{\Gn}
|\tr(AUBV)|\dd m(V)\dd m(U).
\]
Thus $U$ and $V$ are independent Haar matrices in $\Gn$. Cyclicity of the
trace shows that averaging $|\tr(LAR B)|$ over independent Haar
matrices $L,R$ gives the same expression. In particular, averaging the
left and right isometries of $X_n$ produces $H_n(A,B)$.

The two averages enter the proof in different ways. For fixed $U$, the
average in $V$ is $F_n(AUB)$, so Lemma~\ref{lem:uniform} controls it by
the Hilbert--Schmidt norm of $AUB$. The average in $U$ then depends on
how much this norm varies. The mean of $\|AUB\|_2^2$ is $\|A\|_2^2\|B\|_2^2/n$.
The variance estimate below controls the loss in passing from the
square root of this mean to the average of $\|AUB\|_2$.

\subsection{A uniform upper bound for projection constants}

\begin{proposition}\label{prop:universal-upper}

For every $n\geq1$ and every symmetric Banach sequence lattice $E^n$,

\[
\pi_1(X_n)\geq\frac{n}{c+\varepsilon_n},\quad
\frac{\lambda(X_n)}n\leq c+\varepsilon_n.
\]
No assumption on the fundamental function is required.
\end{proposition}
\begin{proof}
For fixed $U$, Lemma~\ref{lem:uniform} applied to $AUB$ gives
\[
H_n(A,B)\leq\frac{c+\varepsilon_n}{\sqrt n}
\int_{\Gn}\|AUB\|_2\dd m(U).
\]
The first Haar moment identity is
\[
\int_{\Gn}UDU^*\dd m(U)=\frac{\tr D}{n}I_n,
\quad D\in M_n(\K).
\]
Indeed, the integral commutes with all matrices in $\Gn$ and hence is
scalar, while taking traces determines that scalar. It follows that
\[
\int_{\Gn}\|AUB\|_2^2\dd m(U)
=\frac{\|A\|_2^2\|B\|_2^2}{n}.
\]
Cauchy--Schwarz therefore yields
\[
H_n(A,B)\leq(c+\varepsilon_n)
\frac{\|A\|_2\|B\|_2}{n}.
\]

Let $\mu$ be an optimal Pietsch measure on $B_{X_n^*}$. For fixed $A$,
apply its domination inequality to $LAR$, and integrate over
independent Haar matrices $L,R$. Invariance of the norm and Tonelli's
theorem give
\[
\begin{aligned}
\|A\|_{X_n}
&\leq\pi_1(X_n)\int_{B_{X_n^*}}H_n(A,B)\dd\mu(B)\\
&\leq\pi_1(X_n)(c+\varepsilon_n)
\frac{a_E\|A\|_2}{n}.
\end{aligned}
\]
Taking the supremum of $\|A\|_{X_n}/\|A\|_2$ gives $a_E$ on the
left. Cancellation proves the summing-norm bound. The symmetry identity
from Lemma~\ref{lem:symmetries},
\[
\lambda(X_n)\pi_1(X_n)=n^2,
\]
gives the projection-constant bound.
\end{proof}

\subsection{The second Haar moment and a lower averaging estimate}

\begin{lemma}\label{lem:quadratic-variance}
Let $n\geq2$ and let $C,D\in M_n(\K)$ be positive semidefinite
(self-adjoint over $\C$ and symmetric over $\R$). For a Haar matrix
$U\in\Gn$, set $Q=\tr(CUDU^*)$. Then
\[
\mathbb E Q=\frac{\tr C\,\tr D}{n},
\]
and
\[
\operatorname{Var}Q
=v_{n,\K}
(\tr(C^2)-(\tr C)^2/n)
(\tr(D^2)-(\tr D)^2/n),
\]
where
\[
v_{n,\R}:=\frac{2}{(n-1)(n+2)},\quad
v_{n,\C}:=\frac{1}{n^2-1}.
\]
For nonzero $C,D$, put
\[
\eta:=\frac{\tr(C^2)}{(\tr C)^2},\quad
\tau:=\frac{\tr(D^2)}{(\tr D)^2}.
\]
Then
\[
\frac{\operatorname{Var}Q}{(\mathbb E Q)^2}
=v_{n,\K}(n\eta-1)(n\tau-1)
\leq\kappa_{\K}\tau,
\]
where $\kappa_{\R}=2$ and $\kappa_{\C}=1$.
More precisely, the relative variance is bounded by
$2(n\tau-1)/(n+2)$ over $\R$ and by $(n\tau-1)/(n+1)$ over $\C$.
\end{lemma}
\begin{proof}
Orthogonal or unitary diagonalization and Haar invariance reduce the
calculation to $C=\operatorname{diag}(c_1,\ldots,c_n)$ and
$D=\operatorname{diag}(d_1,\ldots,d_n)$, with nonnegative entries.
Write $U=(u_{ij})$ and $p_{ij}=|u_{ij}|^2$. Then
\[
Q=\sum_{i,j=1}^n c_i d_j p_{ij},\quad
\mathbb E p_{ij}=\frac1n.
\]
The latter identity follows from permutation invariance and the unit
norm of each row, and proves the expectation formula.

The joint second moments of the $p_{ij}$ over $\C$ are
\[
\mathbb E(p_{ij}p_{kl})=
\begin{cases}
2/(n(n+1)),&i=k,\ j=l,\\
1/(n(n+1)),&i=k,\ j\ne l,\\
1/(n(n+1)),&i\ne k,\ j=l,\\
1/(n^2-1),&i\ne k,\ j\ne l.
\end{cases}
\]
Over $\R$ they are
\[
\mathbb E(p_{ij}p_{kl})=
\begin{cases}
3/(n(n+2)),&i=k,\ j=l,\\
1/(n(n+2)),&i=k,\ j\ne l,\\
1/(n(n+2)),&i\ne k,\ j=l,\\
(n+1)/(n(n-1)(n+2)),&i\ne k,\ j\ne l.
\end{cases}
\]
A derivation in each field follows. Let $(z_1,\ldots,z_n)$ be the
first row and put $a=\mathbb E|z_1|^4$ and
$b=\mathbb E|z_1|^2|z_2|^2$. Right invariance implies that
$(z_1+z_2)/\sqrt2$ has the same law as $z_1$.
Over $\C$, invariance under separate coordinate phases cancels the
unbalanced mixed terms in the fourth-power expansion, giving
\[
a=\frac14(2a+4b),\quad a=2b.
\]
Over $\R$, sign invariance cancels the terms with an odd power of either
coordinate. Expansion of $(z_1+z_2)^4$ therefore gives
\[
a=\frac14(2a+6b),\quad a=3b.
\]
In both fields, taking expectations in $(\sum_j|z_j|^2)^2=1$ yields
\[
na+n(n-1)b=1.
\]
Thus
\[
(a,b)=
\begin{cases}
(3/(n(n+2)),\ 1/(n(n+2))),&\K=\R,\\
(2/(n(n+1)),\ 1/(n(n+1))),&\K=\C.
\end{cases}
\]
The same calculation for columns proves the common-column cases.
For distinct rows and columns, permutation invariance makes
$\mathbb E(p_{11}p_{22})$ a common value $e$. Multiplying
$\sum_l p_{2l}=1$ by $p_{11}$ and taking expectations gives
\[
b+(n-1)e=\frac1n.
\]
Substitution of the two values of $b$ proves the remaining entries in
both tables.

For the variance calculation, set
\[
S_C:=\sum_i c_i,\quad T_C:=\sum_i c_i^2,\quad
S_D:=\sum_j d_j,\quad T_D:=\sum_j d_j^2.
\]
Separating equal indices, a common row, a common column, and pairs with
both indices distinct gives, in either field,
\[
\begin{aligned}
\mathbb E Q^2
={}&aT_CT_D
+b[T_C(S_D^2-T_D)+(S_C^2-T_C)T_D]\\
&+e(S_C^2-T_C)(S_D^2-T_D).
\end{aligned}
\]
Substitution of the complex values gives
\[
\mathbb E Q^2
=\frac{S_C^2S_D^2+T_CT_D
-(T_CS_D^2+S_C^2T_D)/n}{n^2-1}.
\]
Substitution of the real values gives
\[
\mathbb E Q^2
=\frac{(n+1)S_C^2S_D^2+2nT_CT_D
-2(T_CS_D^2+S_C^2T_D)}{n(n-1)(n+2)}.
\]
In each case, subtracting $(\mathbb E Q)^2=S_C^2S_D^2/n^2$ yields
\[
\operatorname{Var}Q
=v_{n,\K}(T_C-S_C^2/n)(T_D-S_D^2/n),
\]
which is the asserted formula.

For nonzero positive semidefinite matrices, Cauchy--Schwarz and
nonnegativity of the eigenvalues give $1/n\leq\eta,\tau\leq1$.
Division by $(\mathbb E Q)^2$ now gives the relative variance formula.
Since $n\eta-1\leq n-1$, its real and complex upper bounds are,
respectively,
\[
\frac{2(n\tau-1)}{n+2}\leq2\tau,\quad
\frac{n\tau-1}{n+1}\leq\tau.
\]
This proves the lemma, including cases where one of the matrices is a
nonzero scalar multiple of the identity, for which the variance vanishes.
If either matrix is zero, the expectation and variance formulas hold
with both sides zero; the relative variance is only asserted in the
nonzero case.
\end{proof}

\begin{lemma}\label{lem:two-sided-average}

Let $n\geq n_0$ and $B\in M_n(\K)$ be nonzero, and put
\[
h:=\|B\|_2,\quad
\tau(B):=\frac{\tr((BB^*)^2)}{\|B\|_2^4}.
\]

For every $A\in M_n(\K)$,
\[
(c-\varepsilon_n)(1-\kappa_{\K}\tau(B)/2)
\frac{\|A\|_2h}{n}
\leq H_n(A,B)
\leq(c+\varepsilon_n)\frac{\|A\|_2h}{n}.
\]
The constants are independent of $A$, $B$, and the sequence norm.
\end{lemma}
\begin{proof}
The assertion is immediate for $A=0$. For $A\ne0$, let
\[
Q:=\|AUB\|_2^2
=\tr(A^*A\,U BB^*U^*),\quad
\mu_Q:=\mathbb E Q=\frac{\|A\|_2^2h^2}{n}>0.
\]
Lemma~\ref{lem:quadratic-variance} gives
\[
\frac{\operatorname{Var}Q}{\mu_Q^2}\leq\kappa_{\K}\tau(B).
\]
For every nonnegative random variable $T$ with $\mathbb ET=1$,
\[
1-\mathbb E\sqrt T
=\frac12\mathbb E(\sqrt T-1)^2
\leq\frac12\mathbb E(T-1)^2,
\]
since $|\sqrt t-1|\leq|t-1|$ for $t\geq0$. Applying this inequality
to $T=Q/\mu_Q$ yields
\[
\mathbb E\sqrt{Q/\mu_Q}
\geq1-\frac{\operatorname{Var}Q}{2\mu_Q^2}
\geq1-\frac{\kappa_{\K}}2\tau(B).
\]
Jensen's inequality supplies the opposite estimate
$\mathbb E\sqrt{Q/\mu_Q}\leq1$. Consequently,
\[
(1-\kappa_{\K}\tau(B)/2)\frac{\|A\|_2h}{\sqrt n}
\leq\mathbb E_U\|AUB\|_2
\leq\frac{\|A\|_2h}{\sqrt n}.
\]
For each fixed $U$, Lemma~\ref{lem:uniform} bounds
$\mathbb E_V|\tr(AUBV)|$ between
$(c-\varepsilon_n)\|AUB\|_2/\sqrt n$ and
$(c+\varepsilon_n)\|AUB\|_2/\sqrt n$.

Since $n\geq n_0$, the factor $c-\varepsilon_n$ is positive.
Integration in $U$ and the preceding bounds for $\mathbb E_U\|AUB\|_2$
now give the asserted inequalities.
\end{proof}

\subsection{Near-maximal Euclidean vectors in the dual ball}

\begin{theorem}\label{thm:dual-delocalization}
For each $n$, let $y^{(n)}\in B_{(E^n)'}$ be nonzero and write
\[
h_n:=\|y^{(n)}\|_2,\quad
\eta_n:=\frac{h_n}{a_{E^n}}\leq1,\quad
\tau_n:=\frac{\sum_{j=1}^n|y_j^{(n)}|^4}{h_n^4}.
\]

For each $n\geq n_0$ such that $\kappa_{\K}\tau_n<2$,
\[
\frac{n}{c+\varepsilon_n}
\leq\pi_1(X_n)
\leq\frac{n}{(c-\varepsilon_n)(1-\kappa_{\K}\tau_n/2)\eta_n},
\]
and
\[
(c-\varepsilon_n)(1-\kappa_{\K}\tau_n/2)\eta_n
\leq\frac{\lambda(X_n)}n\leq c+\varepsilon_n.
\]
In particular, if
\[
\eta_n\longrightarrow1,\quad \tau_n\longrightarrow0,
\]
then
\[
\frac{\pi_1(X_n)}n\longrightarrow c_{\K}^{-1},\quad
\frac{\lambda(X_n)}n\longrightarrow c_{\K}.
\]
The condition $\tau_n\to0$ is equivalent to
\[
\frac{\|y^{(n)}\|_\infty}{\|y^{(n)}\|_2}\longrightarrow0.
\]
\end{theorem}
\begin{proof}
Set $B_n=\operatorname{diag}(y^{(n)})$. By trace duality,
$B_n\in B_{X_n^*}$, and all matrices $UB_nV$ also belong to that ball.
Lemma~\ref{lem:two-sided-average} gives
\[
H_n(A,B_n)\geq(c-\varepsilon_n)(1-\kappa_{\K}\tau_n/2)
\frac{\|A\|_2h_n}{n}.
\]
Since $\|A\|_{X_n}\leq a_{E^n}\|A\|_2$, it follows that
\[
\|A\|_{X_n}
\leq\frac{n}{(c-\varepsilon_n)(1-\kappa_{\K}\tau_n/2)\eta_n}
H_n(A,B_n).
\]
The image of product Haar measure under $(U,V)\mapsto UB_nV$ is a
probability measure on the dual unit ball. The preceding inequality is
therefore a Pietsch domination inequality and proves the upper bound
for $\pi_1(X_n)$. Proposition~\ref{prop:universal-upper} gives the lower
bound. The identity $\lambda(X_n)\pi_1(X_n)=n^2$ proves both bounds for
$\lambda(X_n)$. Taking limits gives the two asymptotic formulas.

For the equivalence of the delocalization conditions, put
$t_n=\|y^{(n)}\|_\infty/h_n$. Then
\[
t_n^4\leq\tau_n\leq t_n^2.
\]
The first inequality retains a largest coordinate in the sum defining
$\tau_n$. The second follows from
$\sum_j|y_j^{(n)}|^4\leq\|y^{(n)}\|_\infty^2h_n^2$.
Thus $\tau_n\to0$ if and only if $t_n\to0$.
\end{proof}

The theorem requires only a single suitable vector in each dual ball.
No transitivity assumption on the entire dual sphere, or representation
of the dual ball as the convex hull of one orbit, is needed. For each fixed scalar field, its
quantitative estimates are uniform over families for which
$\eta_n\to1$ and $\tau_n\to0$ uniformly.

\begin{samepage}
\begin{corollary}\label{cor:divergent-embedding}
Suppose that $\|e_j\|_{E^n}=1$ and
\[
a_{E^n}=\|\id\colon \ell_2^n\to E^n\|\longrightarrow\infty.
\]
Then
\[
\frac{\pi_1(X_n)}n\longrightarrow c_{\K}^{-1},\quad
\frac{\lambda(X_n)}n\longrightarrow c_{\K}.
\]

For each $n\geq n_0$ with $a_{E^n}>\sqrt{\kappa_{\K}/2}$,
\[
(c-\varepsilon_n)\bigg(1-\frac{\kappa_{\K}}{2a_{E^n}^2}\bigg)
\leq\frac{\lambda(X_n)}n\leq c+\varepsilon_n.
\]
No condition on $\varphi_E(n)$ is required.
\end{corollary}
\end{samepage}
\begin{proof}
Compactness of the dual ball supplies a vector $y^{(n)}$ such that
\[
\|y^{(n)}\|_{(E^n)'}\leq1,\quad
\|y^{(n)}\|_2=a_{E^n}.
\]
For every coordinate, duality and normalization give
\[
|y_j^{(n)}|\leq
\|y^{(n)}\|_{(E^n)'}\|e_j\|_{E^n}\leq1.
\]
Consequently, $\eta_n=1$ and
\[
\tau_n\leq\frac{\|y^{(n)}\|_\infty^2}{\|y^{(n)}\|_2^2}
\leq a_{E^n}^{-2}\longrightarrow0.
\]
Theorem~\ref{thm:dual-delocalization} proves all assertions.
\end{proof}

The comparison condition in Theorem~\ref{thm:asymptotics} also fits the
new criterion over either field. Indeed, the vector
\[
y^{(n)}:=\frac{\varphi_E(n)}n(1,\ldots,1)
\]
has dual norm one by the identity
$\varphi_E(n)\varphi_{E'}(n)=n$. For this choice,
\[
h_n=\frac{\varphi_E(n)}{\sqrt n},\quad
\eta_n=\frac1{r_{E^n}},\quad \tau_n=\frac1n.
\]
Thus $r_{E^n}\to1$ implies the hypotheses of
Theorem~\ref{thm:dual-delocalization}. The earlier theorem gives direct
comparison estimates in terms of the fundamental function and embedding
norm, while the present criterion also accommodates other near-maximal
dual vectors.

In particular, if $\varphi_E(n)=\gamma_n\sqrt n$ with $\gamma_n\to1$,
the common limit follows either from $a_{E^n}/\gamma_n\to1$ or from
$a_{E^n}\to\infty$. The first condition is the earlier sharp comparison;
the second follows from Corollary~\ref{cor:divergent-embedding}. The
near-maximal dual-vector hypothesis allows further families in which
$a_{E^n}$ stays bounded.

\subsection{A Lorentz endpoint}

The following application fixes the norm explicitly, since equivalent
Lorentz norms need not have identical sharp asymptotic constants.
For $x\in\K^n$, let $x^*=(x_1^*,\ldots,x_n^*)$ be the decreasing
rearrangement of its coordinate moduli. Define
\[
w_j:=\sqrt j-\sqrt{j-1},\quad
\|x\|_{E^n}:=\sum_{j=1}^n w_jx_j^*.
\]
The positive decreasing weights make this a symmetric Banach sequence
norm. More explicitly, the rearrangement inequality writes it as the
maximum, over coordinate permutations, of weighted sums of coordinate
moduli; each such sum satisfies the triangle inequality. Also
$w_1=1$, so the coordinate vectors are normalized, and
\[
\varphi_n(k)=\sum_{j=1}^k w_j=\sqrt k,\quad 1\leq k\leq n.
\]
This is the Lorentz norm with fundamental function $k\mapsto\sqrt k$,
denoted by $d^n(w,1)$, consistently with \cite[Section~3]{LM}.

\begin{corollary}\label{cor:lorentz-endpoint}
For $E^n=d^n(w,1)$ with the weights just defined,
\[
\lim_{n\to\infty}
\frac{\lambda(\mathbb S_{E}^n(\K))}{n}
=c_{\K},\quad
\lim_{n\to\infty}
\frac{\pi_1(\mathbb S_{E}^n(\K))}{n}
=c_{\K}^{-1}.
\]
Nevertheless, their comparison parameters satisfy
\[
r_{E^n}\sim\frac12\sqrt{\log n}\longrightarrow\infty.
\]
\end{corollary}
\begin{proof}
Put $w^{(n)}=(w_1,\ldots,w_n)$ and
\[
h_n:=\|w^{(n)}\|_2.
\]
Cauchy--Schwarz gives $\|x\|_{E^n}\leq h_n\|x\|_2$. Since the weights
are decreasing, equality is attained at $x=w^{(n)}/h_n$. Thus
\[
a_{E^n}=h_n.
\]
Moreover, for every $x\in\K^n$, the rearrangement inequality gives
\[
\sum_{j=1}^n|x_j|w_j\leq\sum_{j=1}^n x_j^*w_j=\|x\|_{E^n}.
\]
Hence $w^{(n)}$ belongs to the dual unit ball; its dual norm is exactly
one by testing at $e_1$.

The identity
\[
w_j=\frac1{\sqrt j+\sqrt{j-1}}
\]
implies, for $j\geq2$,
\[
\frac1{4j}\leq w_j^2\leq\frac1{4(j-1)}.
\]
Summing these bounds, including $w_1=1$, proves
\[
h_n^2=\frac14\log n+O(1),\quad
h_n\sim\frac12\sqrt{\log n}\longrightarrow\infty.
\]
Corollary~\ref{cor:divergent-embedding} now gives both limits.
Since $\varphi_E(n)=\sqrt n$, the earlier comparison parameter is
$r_{E^n}=a_{E^n}=h_n$, which proves the final assertion.

The explicit dual vector also gives a sharper description of the error
from the second average. Indeed,
\[
\sum_{j=1}^n w_j^4
\leq1+\frac1{16}\sum_{j=1}^\infty\frac1{j^2}<\infty.
\]
For $y^{(n)}=w^{(n)}$, it follows that
\[
\eta_n=1,\quad
\tau_n=\frac{\sum_{j=1}^n w_j^4}{h_n^4}
=O((\log n)^{-2}).
\]
Since $\varepsilon_n=O(n^{-1/2})$, Theorem~\ref{thm:dual-delocalization}
and the symmetry identity give the quantitative limits
\begin{align*}
\frac{\lambda(\mathbb S_E^n(\K))}{n}
&=c_{\K}+O((\log n)^{-2}),\\
\frac{\pi_1(\mathbb S_E^n(\K))}{n}
&=c_{\K}^{-1}+O((\log n)^{-2}).\qedhere
\end{align*}
\end{proof}

\begin{samepage}
The Lorentz endpoint shows that $r_{E^n}\to1$ is not necessary for
the Hilbert--Schmidt limits. The two criteria are sufficient conditions;
without further assumptions, the limiting constants can change.
Indeed, the Gordon--Lewis tensor-product identity \cite[Theorem~5.6]{GL}
and the classical Hilbert-space projection constants give
\[
\lambda(\Sp{\infty})=\lambda(\ell_2^n(\K))^2,
\]
and therefore
\[
\frac{\lambda(\Sp{\infty})}{n}\longrightarrow c_{\K}^2,\quad
\frac{\pi_1(\Sp{\infty})}{n}\longrightarrow c_{\K}^{-2}.
\]
Since the norms may be chosen independently in each dimension,
alternating $E^n=\ell_1^n$ and $E^n=\ell_\infty^n$ even gives a
family for which neither normalized quantity converges. Thus
Proposition~\ref{prop:universal-upper} provides the general one-sided
conclusions, while dual delocalization supplies the matching bounds.
\end{samepage}

\subsection{Projection constants of subspaces}

The estimates for invariant matrix spaces also give lower bounds
for the projection constants of their subspaces. The bound depends
on the proportion of the ambient dimension occupied by the subspace.

All dimensions are taken over $\K$, and all subspaces carry
the inherited norm.

\begin{proposition}\label{prop:subspace-projection}
Let $X$ be a nonzero finite-dimensional Banach space with enough
symmetries. For every nonzero subspace $Y\subset X$,
\[
\lambda(Y)\geq\frac{\dim Y}{\dim X}\lambda(X).
\]
\end{proposition}
\begin{proof}
Testing the trace-duality formula from Section~\ref{sec:symmetries}
at $\id_{Y}\!/\pi_1(Y)$ gives 
\[
\lambda(Y)\pi_1(Y)\geq\dim Y.
\]
By Hahn--Banach, every functional in $B_{Y^*}$ extends to one in
$B_{X^*}$, so the defining summing inequality on $X$ gives
$\pi_1(Y)\leq\pi_1(X)$. Therefore
\[
\lambda(Y)\geq\frac{\dim Y}{\pi_1(Y)}
\geq\frac{\dim Y}{\pi_1(X)}
=\frac{\dim Y}{\dim X}\lambda(X),
\]
where the last equality uses enough symmetries of $X$.
\end{proof}

For $X_n=\SE$ and a nonzero subspace $Y_n\subset X_n$ of dimension
$d_n$, the proposition gives
\[
\lambda(Y_n)\geq\frac{k_n}{n^2}\lambda(X_n).
\]
In particular, for $Y_n\subset\Sp{1}$,
Theorem~\ref{thm:projection} gives the explicit finite-dimensional lower bound
$\lambda(Y_n)\geq \frac{k_n}{n}a_n(\K)$.
Whenever $\lambda(X_n)/n\to c_{\K}$ and $k_n/n^2\to\theta>0$,
\[
\liminf_{n\to\infty}\frac{\lambda(Y_n)}{\sqrt{k_n}}
\geq c_{\K}\sqrt{\theta}.
\]
This applies, in particular, to the Lorentz endpoint of
Corollary~\ref{cor:lorentz-endpoint} and the Schatten classes in
Corollary~\ref{cor:p}.

The isomorphism inequality for projection constants gives $\lambda(Y)\leq d_{\mathrm{BM}}(Z,Y)\lambda(Z)$ whenever $Z$ is
isomorphic to $Y$, where $d_{\mathrm{BM}}(Z,Y)$ denotes the Banach--Mazur distance between $Z$ and $Y$.
Thus, for $Y\subset X$ as in
Proposition~\ref{prop:subspace-projection},
\[
d_{\mathrm{BM}}(Z,Y)
\geq\frac{\dim Y}{\dim X}\frac{\lambda(X)}{\lambda(Z)}.
\]
In particular, for $Y_n\subset X_n=\SE$ of dimension $k_n$,
\[
d_{\mathrm{BM}}(\ell_\infty^{k_n}(\K),Y_n)
\geq\frac{k_n}{n^2}\lambda(X_n),
\]
since $\lambda(\ell_\infty^{k_n}(\K))=1$. If
$\lambda(X_n)/n\to c_{\K}$ and $k_n/n^2\to\theta>0$, it follows that
\[
\liminf_{n\to\infty}
\frac{d_{\mathrm{BM}}(\ell_\infty^{k_n}(\K),Y_n)}{n}
\geq c_{\K}\theta.
\]

\subsection{Embeddings into \texorpdfstring{$\ell_\infty^N$}{ell-infinity}}

\medskip

An important question in the local theory of Banach spaces is how large $N$ must be for a finite-dimensional  
space to embed into \(\ell_\infty^N\) with prescribed distortion. The following proposition estimates this 
dimension for invariant matrix spaces.

Fix $\gamma>1$ and let $N_n(\gamma)$ be the least integer $N$ for which $X_n=\SE$ embeds linearly into 
$\ell_\infty^N(\K)$ with distortion at most $\gamma$.

\begin{theorem}\label{prop:supremum-embedding}
For $n\geq3$,
\[
\frac{n(n-2)}{48\gamma^2r_{E^n}^{,2}}-\log 4
\leq\log N_n(\gamma)
\leq 2n^2\log\bigl(1+2\gamma/(\gamma-1)\bigr).
\]
Consequently, if $r_{E^n}$ stays bounded, then
$\log N_n(\gamma)\asymp n^2$ for every fixed $\gamma>1$.
This estimate holds uniformly for the Schatten classes $\Sp{p}$,
$1\leq p\leq2$.
\end{theorem}

\begin{proof}
Normalize an embedding into $\ell_\infty^N(\K)$ to have norm one and
inverse norm at most $\gamma$ on its range. By trace duality, each
coordinate is of the form $A\mapsto\tr(AB_j)$ for
$B_j\in B_{X_n^*}$, so $\|B_j\|_2\leq a_{E^n}$. Since
$\|U\|_{X_n}=\varphi_E(n)$ for every $U\in\Gn$,
\[
\max_{1\leq j\leq N}|\tr(UB_j)|\geq\varphi_E(n)/\gamma.
\]
The real and imaginary parts of $\tr(UB_j)$ are
$\|B_j\|_2$-Lipschitz in the Hilbert--Schmidt metric. Over $\C$ their
means are zero by invariance under scalar rotations. Over $\R$ the
entries of $U$ have mean zero on each component of $O(n)$.
Indeed, left multiplication by a diagonal matrix with two minus signs
preserves each component and reverses the sign of any specified row
by choosing that row among the two. Applying Haar
concentration \cite[Theorem~5.17]{MeckesBook} to the two signs of
each real part, and also of each imaginary part over $\C$, gives
\[
\mathbb P\{ |\tr(UB_j)|\geq t\}
\leq4\exp\bigl(-(n-2)t^2/(48a_{E^n}^2)\bigr),
\quad t>0.
\]
Here the complex case uses that at least one part has modulus at least
$t/\sqrt2$, and the real case averages the two component estimates.
The events with $t=\varphi_E(n)/\gamma$ cover $\Gn$. The union bound
and $\varphi_E(n)^2/a_{E^n}^2=n/r_{E^n}^2$ give the lower bound.
 
The upper bound follows from the standard net argument, included here for completeness. 
Put $\delta=1-1/\gamma$ and take a maximal $\delta$-separated set in the unit sphere of $X_n$. 
It is a $\delta$-net. The open balls of radius $\delta/2$ about its points are pairwise disjoint 
and lie in the ball of radius $1+\delta/2$. Comparing volumes in the underlying real space shows 
that the net has at most $(1+2/\delta)^{\dim_{\R}X_n}$ points.

Choose a norm-one functional attaining the norm at each net point. Every unit vector is within
$\delta$ of a net point, so one of these functionals has modulus at least $1-\delta$. The resulting 
coordinate map has distortion at most $\gamma$. Since $\dim_{\R}X_n\leq2n^2$, this proves the upper
bound. For $1\leq p\leq2$, the exact Euclidean comparison gives $r_{E^n}=1$.
\end{proof}

\section{Schur polynomials and complex Haar trace moments}\label{sec:schur}

The complex Haar estimate also admits a proof based on Schur--Weyl
duality. A positive Schur expansion gives explicit two-sided bounds for
even trace moments, uniformly over matrices with fixed Hilbert--Schmidt
norm. These estimates yield an independent proof of the uniform
first-moment limit and provide a representation-theoretic complement
to the normal-approximation argument.

The Schur--Weyl character identity expands $(\tr(AU))^k$ into terms indexed by
partitions of $k$. Schur orthogonality eliminates the mixed terms upon
integration, and the hook formulas bound the denominators of the
remaining terms, which are nonnegative. The required notation
and identities are recalled below. For Schur polynomials
and tableaux, see \cite[Chapter~7]{Stanley}; for compact-group
orthogonality, see \cite[Chapter~5]{Folland}. The matrix-integral viewpoint
is developed in \cite{Zhang}.

A partition $\lambda\vdash k$ is a finite sequence
$\lambda_1\geq\cdots\geq\lambda_\ell>0$ of integers with sum $k$.
Its length is $\ell(\lambda)=\ell$, and its Young diagram is
\[
D_\lambda=\{(i,j):1\leq i\leq\ell,\ 1\leq j\leq\lambda_i\}.
\]
The pair $(i,j)$ denotes the box in row $i$ and column $j$; its content
is $j-i$. A semistandard Young tableau of shape $\lambda$ with entries
in $\{1,\ldots,n\}$ is a filling of these boxes whose entries are weakly
increasing along rows and strictly increasing down columns. The Schur
polynomial in $n$ variables is
\[
s_\lambda(x_1,\ldots,x_n)
=\sum_T\prod_{(i,j)\in D_\lambda}x_{T(i,j)},
\]
where the sum runs over all such tableaux. It is a symmetric homogeneous
polynomial of degree $k$ with nonnegative integer coefficients.
For example,
\[
s_{(1)}(x)=\sum_i x_i,\quad
s_{(2)}(x)=\sum_{i\leq j}x_ix_j,\quad
s_{(1,1)}(x)=\sum_{i<j}x_ix_j.
\]
For $M\in M_n(\C)$, the notation $s_\lambda(M)$ means evaluation at the
eigenvalues of $M$, counted with algebraic multiplicity. In particular,
$s_\lambda(I_n)=s_\lambda(1,\ldots,1)$ and
$s_\lambda(AA^*)\geq0$.

A standard Young tableau of shape $\lambda$ fills the diagram with the
integers $1,\ldots,k$, each used once, increasing along rows and down
columns. Their number is denoted by $f^\lambda$. It is also the dimension
of the irreducible representation of the symmetric group
$\mathfrak S_k$ indexed by $\lambda$. The Schur--Weyl character identity
states that, when $n\geq k$,
\[
(\tr M)^k=\sum_{\lambda\vdash k}f^\lambda s_\lambda(M)
,\quad M\in M_n(\C).
\]
Here every partition of $k$ has length at most $n$.
For $k=2$, this identity is simply
$(\sum_i x_i)^2=s_{(2)}(x)+s_{(1,1)}(x)$.

For $\ell(\lambda)\leq n$, the representation associated with
$s_\lambda$ acts on a Hilbert space
$V_\lambda$ of dimension $d_\lambda=s_\lambda(I_n)$.

In the orthogonal Schur--Weyl decomposition of $(\C^n)^{\otimes k}$,
the summand indexed by $\lambda$ has the form $V_\lambda\otimes W_\lambda$,
where $W_\lambda$ is the irreducible $\mathfrak S_k$-module of
dimension $f^\lambda$. The operator $M^{\otimes k}$ commutes with the
permutation of tensor factors for every matrix $M$. It acts on this
summand as $\rho_\lambda(M)\otimes\id_{W_\lambda}$, even when $M$ is
singular. The inherited inner product gives the adjoint identity below,
and the trace identity is the Schur character formula, extended from
invertible matrices by continuity. In particular,
\[
\rho_\lambda(MN)=\rho_\lambda(M)\rho_\lambda(N),\quad
\rho_\lambda(M^*)=\rho_\lambda(M)^*,\quad
\tr\rho_\lambda(M)=s_\lambda(M).
\]
Its restriction to $U(n)$ is an irreducible unitary representation;
distinct partitions give inequivalent representations. Thus, in
orthonormal bases, Schur orthogonality reads
\[
\int_{U(n)}\rho_\lambda(U)_{ij}
\overline{\rho_\mu(U)_{ab}}\dd m(U)
=\begin{cases}
\delta_{ia}\delta_{jb}/d_\lambda,&\lambda=\mu,\\
0,&\lambda\ne\mu,
\end{cases}
\]
where $\delta_{ia}$ is the Kronecker delta.
Finally, the hook-content formula, combined with the hook-length formula
for $f^\lambda$, gives
\[
d_\lambda=s_\lambda(I_n)
=\frac{f^\lambda}{k!}
\prod_{(i,j)\in D_\lambda}(n+j-i).
\]
These identities express the trace moment as a positive sum whose
denominators admit uniform bounds.

\begin{proposition}\label{prop:moments}
For integers $k\geq1$, $n\geq k$, and $A\in M_n(\C)$,
\[
\frac{k!\,\|A\|_2^{2k}}{(n+k-1)^k}
\leq\int_{U(n)}|\tr(AU)|^{2k}\dd m(U)
\leq\frac{k!\,\|A\|_2^{2k}}{(n-k+1)^k}.
\]
\end{proposition}
\begin{proof}
Set $B_\lambda=\rho_\lambda(A)$. Multiplicativity and the character
identity for $\rho_\lambda$ give
\[
s_\lambda(AU)
=\tr(B_\lambda\rho_\lambda(U))
=\sum_{i,j=1}^{d_\lambda}(B_\lambda)_{ij}\rho_\lambda(U)_{ji}.
\]
For distinct partitions, integration of the product of this expansion
and its conjugate for $\mu$ gives zero by Schur orthogonality.
For equal partitions, only matching indices survive, and hence
\[
\begin{aligned}
\int_{U(n)}|s_\lambda(AU)|^2\dd m(U)
&=\frac1{d_\lambda}\sum_{i,j=1}^{d_\lambda}|(B_\lambda)_{ij}|^2
=\frac{\tr(B_\lambda B_\lambda^*)}{d_\lambda}
=\frac{s_\lambda(AA^*)}{s_\lambda(I_n)}.
\end{aligned}
\]
In the last equality,
$B_\lambda B_\lambda^*=\rho_\lambda(AA^*)$ by the multiplication
and adjoint identities recalled above. Applying the Schur--Weyl
expansion to $(\tr(AU))^k$ and integrating its squared modulus therefore
yields
\[
\int_{U(n)}|\tr(AU)|^{2k}\dd m(U)
=\sum_{\lambda\vdash k}(f^\lambda)^2
\frac{s_\lambda(AA^*)}{s_\lambda(I_n)}
=k!\sum_{\lambda\vdash k}
\frac{f^\lambda s_\lambda(AA^*)}
{\displaystyle\prod_{(i,j)\in D_\lambda}(n+j-i)}.
\]
All numerators are nonnegative. Moreover, the same character identity,
now applied to $AA^*$, gives
\[
\sum_{\lambda\vdash k}f^\lambda s_\lambda(AA^*)
=(\tr(AA^*))^k=\|A\|_2^{2k}.
\]
There are $k$ boxes in $D_\lambda$, and every box satisfies
$|j-i|\leq k-1$. Since $n\geq k$, all factors are positive and
\[
(n-k+1)^k
\leq\prod_{(i,j)\in D_\lambda}(n+j-i)
\leq(n+k-1)^k.
\]
Substitution in the positive sum proves both bounds.
\end{proof}

The fourth moment illustrates the role of the singular values of $A$.
For $n\geq2$, the partitions $(2)$ and $(1,1)$ give a row and a column
of two boxes, respectively. Each has one standard tableau, so
$f^\lambda=1$ in both cases. The contents $0,1$ and $0,-1$ give
denominator products \mbox{$n(n+1)$ and $n(n-1)$}, respectively.

Put $p_1=\tr(AA^*)$ and $p_2=\tr((AA^*)^2)$. The tableau formulas above give
$s_{(2)}(AA^*)=(p_1^2+p_2)/2$ and $s_{(1,1)}(AA^*)=(p_1^2-p_2)/2$. The exact sum in the proof 
becomes
\[
\int_{U(n)}|\tr(AU)|^4\dd m(U)
=\frac{p_1^2+p_2}{n(n+1)}+\frac{p_1^2-p_2}{n(n-1)}
=\frac{2}{n^2-1}(p_1^2-p_2/n).
\]
Thus the fourth moment can vary with $A$ at fixed Hilbert--Schmidt norm.
For $p_1=n$, the bound $0\leq p_2\leq n^2$ gives uniform convergence to $2$.

The moment bounds give an independent proof of the uniform first-moment
limit in the complex case of Lemma~\ref{lem:uniform}. Normalize
$\|A\|_2=\sqrt n$, write $Z_A=\tr(AU)$, and put
$X_A=(Z_A+\overline{Z_A})/2$. The law of $Z_A$ is invariant under
multiplication by $e^{i\theta}$ for every real $\theta$. Thus
$\mathbb E Z_A^j\overline{Z_A}^{\,2k-j}$ is unchanged when multiplied by
$e^{2i(j-k)\theta}$, so it vanishes unless $j=k$. The binomial expansion gives
\[
\mathbb E X_A^{2k}
=\frac{\binom{2k}{k}}{4^k}\mathbb E|\tr(AU)|^{2k}.
\]
Proposition~\ref{prop:moments} consequently implies, for each fixed $k$,
\[
\sup_{\|A\|_2=\sqrt n}
\bigg|\mathbb E X_A^{2k}-\frac{(2k)!}{4^k k!}\bigg|\longrightarrow0.
\]

Let $\phi_{n,A}(t)=\mathbb E\cos(tX_A)$.
Taylor's theorem through degree $2r+1$, with the odd coefficients zero,
gives
\[
\bigg|\phi_{n,A}(t)-\sum_{k=0}^r
\frac{(-1)^kt^{2k}\mathbb E X_A^{2k}}{(2k)!}\bigg|
\leq\frac{t^{2r+2}\mathbb E X_A^{2r+2}}{(2r+2)!}.
\]
For fixed $r$, the moment bounds apply once $n\geq r+1$ and
the convergence is uniform in $A$. Hence
\[
\begin{aligned}
\limsup_{n\to\infty}\sup_{\|A\|_2=\sqrt n}
|\phi_{n,A}(t)-e^{-t^2/4}|
\leq{}&\frac{(t^2/4)^{r+1}}{(r+1)!}
+\bigg|\sum_{k=0}^r\frac{(-t^2/4)^k}{k!}-e^{-t^2/4}\bigg|.
\end{aligned}
\]
Letting $r\to\infty$ proves uniform convergence for each fixed $t$.
The identity
\[
|x|=\frac2\pi\int_0^\infty\frac{1-\cos(tx)}{t^2}\dd t
\]
gives the following formula by Tonelli's theorem and the identity
$\mathbb E|X_A|=(2/\pi)F_n(A)$ from Section~\ref{sec:asymptotics}.
\[
F_n(A)=\int_0^\infty\frac{1-\phi_{n,A}(t)}{t^2}\dd t.
\]
Since $\mathbb E X_A^2=1/2$, the integrands are bounded by
$\min\{1/4,2/t^2\}$. The same bound holds for the limiting integrand.
Thus the absolute difference is bounded by twice this integrable
function. The supremum of the differences over normalized $A$ is
measurable (the parameter sphere is compact and the integrand is
continuous in $A$). Dominated convergence yields
\[
\sup_{\|A\|_2=\sqrt n}
\bigg|F_n(A)-\int_0^\infty\frac{1-e^{-t^2/4}}{t^2}\dd t\bigg|
\longrightarrow0.
\]
Integration by parts gives
\[
\int_0^\infty\frac{1-e^{-t^2/4}}{t^2}\dd t
=\frac12\int_0^\infty e^{-t^2/4}\dd t
=\frac{\sqrt\pi}{2}.
\]
Thus $F_n(A)$ converges uniformly to $\sqrt\pi/2$ on the spheres
$\|A\|_2=\sqrt n$. This establishes the qualitative complex limit
independently of Meckes's theorem. \\

\noindent
\textit{Use of generative AI.}
During revision, the authors considered feedback from an AI-assisted
report. ChatGPT (OpenAI) was used to assist with language editing, to
check that feedback against the manuscript, and to suggest clarifications,
including intermediate steps in proofs. The authors take responsibility for the
final text and its mathematical content.


\end{document}